\documentclass[11pt]{article}
\usepackage[T1]{fontenc}
\usepackage{lmodern,amsmath,amssymb,amsthm,mathtools,microtype}
\usepackage[margin=1in]{geometry}
\usepackage[hidelinks]{hyperref}
\newtheorem{theorem}{Theorem}[section]
\newtheorem{lemma}[theorem]{Lemma}
\newtheorem{corollary}[theorem]{Corollary}
\theoremstyle{definition}
\newtheorem{example}[theorem]{Example}
\theoremstyle{plain}
\newcommand{\F}{\mathbb F_p}
\newcommand{\Span}{\operatorname{span}}
\DeclareMathOperator{\Ann}{Ann}
\newcommand{\cM}{\mathcal M}
\newcommand{\cK}{\mathcal K}
\title{A proof of the Additive Basis Conjecture}
\author{Peter Keevash\thanks{Mathematical Institute,
University of Oxford, Oxford, UK. Email: keevash@maths.ox.ac.uk.
Supported by ERC Advanced Grant 883810.}}
\date{}
\begin{document}
\maketitle
\begin{abstract}
We prove the additive basis conjecture of Jaeger, Linial, Payan and Tarsi in the following stronger form: 
for any prime $p$, given $2(p-1)$ bases of $\mathbb F_p^n$, 
one can select $(p-1)n$ of their vectors such that 
every vector in $\mathbb F_p^n$ is a sum of some of the selected vectors.
\end{abstract}

\section{Introduction}
An \emph{additive basis} of a vector space $V$ is a list of vectors whose subset sums cover $V$. 
Given a  finite set $E$ and a vector $v_e$ for each $e\in E$,
we call $E$ a set of labelled vectors and write
\(
 \Sigma(E)=\left\{\sum_{e\in E'}v_e:E'\subseteq E\right\}.
\)
Thus $E$ is an additive basis if $\Sigma(E)=V$.

\subsection{The additive basis conjecture}
The additive basis conjecture of Jaeger, Linial, Payan and Tarsi \cite{jlpt} asserts that for every prime $p$ there exists an integer $C(p)$ such that, for every $n$, the union with repetitions of any $C(p)$ bases of $\F^n$ is an additive basis of $\F^n$. This question is closely related to the study of flows in graphs. We prove the following stronger statement.

\begin{theorem}\label{thm:abc}
Let $p$ be a prime and let $E$ be the union of $2(p-1)$ labelled bases of $V=\F^n$. There is a subset $S\subseteq E$ of $(p-1)n$ labelled vectors such that $\Sigma(S)=V$.
\end{theorem}

Alon, Linial and Meshulam \cite{alm} obtained an $O_p(\log n)$ bound on the number of bases. De Quehen and Hatami \cite{dh} established growth bounds in a more general sumset setting. Esperet, de Joannis de Verclos, Le and Thomass\'e \cite{evlt} proved the conjecture when every vector has at most two nonzero coordinates. Nagy, Pach and Tomon \cite{npt} proved that for $p\ge5$ there is a set of $O(\log p)$ coefficients such that every vector is a linear combination of the vectors in any union of $p$ bases using only these coefficients.
For $p=2$ a single basis suffices. For $p=3$, Yu \cite{yu} proved the conjecture with four bases, as in Theorem~\ref{thm:abc}. For odd primes, the stronger conjecture that $p$ bases suffice \cite{jlpt} would follow from a conjecture of Alon, Linial and Meshulam on permanents (see below).

\subsection{Permanents and additive bases}
We will deduce Theorem~\ref{thm:abc} from Theorem~\ref{thm:ann} below. We first describe the connection with permanents.
Write $\operatorname{per}(M)$ for the permanent of a square matrix $M$. The \emph{permanent rank} $\operatorname{perk}(M)$ of any matrix $M$ is the maximum order of a square submatrix with nonzero permanent, where the $0\times0$ matrix has permanent $1$. Write $M^{[p-1]}$ for the matrix obtained by repeating each row of $M$ exactly $p-1$ times.

Alon, Linial and Meshulam \cite[Conjecture~4.3]{alm} conjectured that if $A_1,\ldots,A_p$ are nonsingular $n\times n$ matrices over $\F$, then $M=[A_1\ \cdots\ A_p]$ satisfies
\begin{equation}\label{eq:almpermanent}
 \operatorname{perk}(M^{[p-1]})=(p-1)n.
\end{equation}
In their original formulation one appends $n$ rows to $M^{[p-1]}$ to obtain a square matrix with nonzero permanent.
Yu \cite[Theorem~3]{yu} proved that for any four nonsingular $n\times n$ matrices $A_1,\ldots,A_4$ over a field of characteristic three,
\[
 \operatorname{perk}\bigl([A_1\ A_2\ A_3\ A_4]^{[2]}\bigr)=2n.
\]
Alon, Linial and Meshulam \cite[Corollary~3.4]{alm} showed that for any $n$-row matrix $M$ over $\F$ with labelled column set $E$, \eqref{eq:almpermanent} implies that some $S\subseteq E$ of size $(p-1)n$ satisfies $\Sigma(S)=\F^n$. For odd $p$, they proved \eqref{eq:almpermanent} when $M$ is formed by concatenating $t\ge p-1$ nonsingular $n\times n$ matrices and
\(
 \left(1-\frac1{p-1}\right)^{t-p+2}n<1;
\)
see Lemma~3.6 and the proof of Proposition~3.1 in \cite{alm}. We prove \eqref{eq:almpermanent} for $t=2(p-1)$ by bounding the permanent rank for arbitrary lists of columns.

To see the equivalence of \eqref{eq:almpermanent} for $t=p$ with \cite[Conjecture~4.3]{alm}, expand the permanent of the completed matrix along the appended rows to find a set $S$ of $(p-1)n$ columns with $\operatorname{per}(M_S^{[p-1]})\ne0$, where $M_S$ denotes the submatrix on $S$. Conversely, given such an $S$, appending the standard coordinate rows indexed by the columns outside $S$ gives a matrix with permanent $\operatorname{per}(M_S^{[p-1]})$.

\subsection{The annihilator theorem}
Now we will state a theorem on common annihilators, which implies our main result Theorem \ref{thm:abc}
via a standard application of the Combinatorial Nullstellensatz (see Section \ref{sec:reduction}).
Throughout, $p$ is prime and $V$ is an $n$-dimensional vector space over $\F$. 
We will work in the squarefree polynomial algebra as in \cite{yu}.
For a finite set $E$ of labelled vectors in $V$ and a field $K$ of characteristic $p$, put
\[
 A_K(E)=K[x_e:e\in E]/(x_e^2:e\in E),\qquad A(E)=A_{\F}(E).
\]
Write $A_K(E)_d$ for the span of the squarefree monomials of degree $d$, with $A_K(E)_d=0$ for $d<0$, and similarly for $A(E)_d$. To each $\nu$ in the dual space $V^*$ we associate the linear form
\[
 u(\nu)=\sum_{e\in E}\nu(v_e)x_e\in A(E)_1.
\]
Let $r(E)$ be the maximum size of a union of $2(p-1)$ pairwise disjoint independent subsets of $E$.

\begin{theorem}\label{thm:ann}
Let $E$ be any finite set of labelled vectors in $V$ and let $d\in\mathbb Z_{\ge0}$. If $0\ne z\in A(E)_d$ satisfies $u(\nu)z=0$ for every $\nu\in V^*$, then $2d\ge r(E)$.
\end{theorem}

\begin{corollary}\label{cor:permanent}
Let $M$ be an $n$-row matrix over $\F$ with labelled column set $E$, regarded as a set of labelled vectors in $\F^n$. Then
\[
 \operatorname{perk}(M^{[p-1]})\ge\lceil r(E)/2\rceil.
\]
\end{corollary}

In particular, if $r(E)=2(p-1)n$, then Corollary~\ref{cor:permanent} gives \eqref{eq:almpermanent}. Theorem~\ref{thm:ann} is sharp, as we show in the concluding remarks.
To prove Corollary~\ref{cor:permanent} we first find a nonzero product of linear forms. Write $[m]=\{1,\ldots,m\}$ for $m\in\mathbb Z_{\ge0}$. Choose a basis $a_1,\ldots,a_n$ of $V$ with dual basis $\lambda_1,\ldots,\lambda_n$. Write $v_e=\sum_i v_{ie}a_i$ and $u_i=u(\lambda_i)=\sum_{e\in E}v_{ie}x_e$.

\begin{corollary}\label{cor:maxprod}
For any finite set $E$ of labelled vectors in $V$, there exist integers $\alpha_i$ with $0\le\alpha_i\le p-1$ for $i\in[n]$ such that
\[
 \prod_{i=1}^n u_i^{\alpha_i}\ne0,\qquad 2\sum_{i=1}^n\alpha_i\ge r(E).
\]
\end{corollary}

\begin{proof}[Proof of Corollary~\ref{cor:permanent}]
The monomials $x_I=\prod_{e\in I}x_e$ for $I\subseteq E$ form a basis of $A(E)$, since the ideal $(x_e^2:e\in E)$ is spanned by the monomials divisible by some $x_e^2$. We have $x_\varnothing=1$. For a monomial $m$ write $[m]f$ for its coefficient in a polynomial $f$, using the same notation for coefficients in the basis $(x_I:I\subseteq E)$ of $A(E)$.

Take $V=\F^n$ with its standard basis and let $v_e$ be column $e$ of $M$. Choose $\alpha_i$ by Corollary~\ref{cor:maxprod} and then $S\subseteq E$ with $[x_S]\prod_i u_i^{\alpha_i}\ne0$. Every monomial in $\prod_i u_i^{\alpha_i}$ has degree $\sum_i\alpha_i$, so $|S|=\sum_i\alpha_i\ge\lceil r(E)/2\rceil$. Let $T=\{(i,j):i\in[n],\,j\in[\alpha_i]\}$ index the first $\alpha_i$ copies of each row $i$ in $M^{[p-1]}$. Expanding the product gives
\[
 [x_S]\prod_i u_i^{\alpha_i}
 =\sum_{\substack{\pi:T\to S\\\pi\text{ bijective}}}\prod_{(i,j)\in T}v_{i,\pi(i,j)}
 =\operatorname{per}\bigl((M^{[p-1]})_{T,S}\bigr),
\]
where the submatrix has rows $T$ and columns $S$. Thus $\operatorname{perk}(M^{[p-1]})\ge |S|$.
\end{proof}

\begin{proof}[Proof of Corollary~\ref{cor:maxprod}]
For any linear form $L=\sum_{e\in E}c_ex_e$ in $A_K(E)$, commutativity, characteristic $p$ and $x_e^2=0$ give
\begin{equation}\label{eq:nilpotence}
 L^p=\sum_{e\in E}c_e^px_e^p=0.
\end{equation}
Choose a nonzero product $z=\prod_i u_i^{\alpha_i}$ with nonnegative integer exponents and $\sum_i\alpha_i$ maximal (the product $1$ is nonzero). By \eqref{eq:nilpotence}, all exponents are at most $p-1$. By maximality, $u_i z=0$ for every $i$, so $u(\nu)z=0$ for every $\nu\in V^*$, since $u(\nu)$ is a linear combination of the $u_i$. As $z\in A(E)_{\sum_i\alpha_i}$, Theorem~\ref{thm:ann} gives $2\sum_i\alpha_i\ge r(E)$.
\end{proof}

\subsection{Applications}\label{sec:intro-applications}
We can also prescribe a set of permitted coefficients for each vector. 
We bound the number of vectors that can be represented in this way 
and give an application to graph flows. 

\begin{corollary}\label{cor:lists}
Let $E$ be a finite set of labelled vectors containing $t$ disjoint bases of $V=\F^n$, where $t\ge0$. Let $2\le\ell\le p$ be an integer and let $A_e\subseteq\F$ have size at least $\ell$ for every $e\in E$. Then
\[
 \left|\left\{\sum_{e\in E}a_ev_e:a_e\in A_e\text{ for every }e\in E\right\}\right|
 \ge p^{n\min\{1,t(\ell-1)/(2(p-1))\}}.
\]
In particular, if $t(\ell-1)\ge2(p-1)$ then every vector in $V$ has such a representation.
\end{corollary}

Taking $A_e=\{0,1\}$ for every $e$ shows that the union of $p-1$ bases of $\F^n$ has at least $p^{n/2}$ distinct subset sums.

For an oriented graph and a flow $f\in\F^E$, the boundary $(Bf)_v$ at a vertex $v$ is the sum of the $f_e$ over edges leaving $v$ minus the sum over edges entering $v$.

\begin{corollary}\label{cor:listflows}
Let $G$ be a finite loopless multigraph with nonempty vertex set $N$ and edge set $E$, with a fixed orientation and nonempty lists $A_e\subseteq\F$ on its edges. Suppose every partition $\mathcal P$ of $N$ satisfies
\begin{equation}\label{eq:flowcapacity}
 \sum_{e\text{ crossing }\mathcal P}(|A_e|-1)\ge 2(p-1)(|\mathcal P|-1),
\end{equation}
where an edge crosses $\mathcal P$ if its ends belong to different parts. Then every $\beta\in\F^N$ with $\sum_{v\in N}\beta_v=0$ is the boundary of a flow $f$ with $f_e\in A_e$ for all $e\in E$. In particular, if $\ell$ is an integer with $2\le\ell\le p$ and every $|A_e|\ge\ell$, then edge-connectivity at least $\lceil 4(p-1)/(\ell-1)\rceil$ suffices.
\end{corollary}

Taking $\ell=2$, we can prescribe two distinct values on each edge of a $(4p-4)$-edge-connected graph. For odd $p$ this improves the sufficient edge-connectivity of Esperet, de Joannis de Verclos, Le and Thomass\'e \cite[Theorem~8]{evlt} from $(6p-8)(p-1)$ to $4p-4$.

\subsection{Reduction to the annihilator theorem}\label{sec:reduction}

We conclude this section by reducing our main theorem to the annihilator theorem.

\begin{proof}[Proof of Theorem~\ref{thm:abc} from Theorem~\ref{thm:ann}]
Let $M$ have columns $v_e$ for $e\in E$. As $r(E)=2(p-1)n$, Corollary~\ref{cor:permanent} gives a set $S\subseteq E$ of $(p-1)n$ columns with $\operatorname{per}(M_S^{[p-1]})\ne0$.

Following Alon, Linial and Meshulam \cite[Corollary~3.4]{alm}, for $y\in\F^n$ consider the polynomial
\[
 f_y(t)=\prod_{i=1}^n\left(1-\left(\sum_{e\in S}v_{ie}t_e-y_i\right)^{p-1}\right).
\]
Its degree is at most $|S|$. Taking the degree-$(p-1)$ part of each factor and assigning the variables bijectively to the $(p-1)n$ linear factors gives
\[
 \left[\prod_{e\in S}t_e\right]f_y
 =(-1)^n\operatorname{per}(M_S^{[p-1]})\ne0.
\]
By the Combinatorial Nullstellensatz \cite[Theorem~1.2]{alon}, applied with exponent $1$ and set $\{0,1\}$ for each variable, there is $t\in\{0,1\}^S$ with $f_y(t)\ne0$. By Fermat's little theorem each $\sum_{e\in S}v_{ie}t_e-y_i$ must be zero. Thus $y=\sum_{e\in S:t_e=1}v_e$, proving $\Sigma(S)=V$.
\end{proof}

It remains to prove Theorem~\ref{thm:ann}. Given $z\in A(E)_d$ with $2d<r(E)$ and $u_i z=0$ for all $i$, we must show that $z=0$. Following an idea of Yu, we first consider the equation $Lz=0$ for a linear combination $L$ of the $u_i$. We take the coefficients of this combination to be indeterminates. In Section~\ref{sec:motivation} we explain how to solve an auxiliary system of equations over the field of rational functions. The main difficulty is to obtain a solution with polynomial coefficients, as setting the indeterminates equal to zero will then give $z=0$. We overcome this difficulty in Sections~\ref{sec:complex} and~\ref{sec:dimension-reduction}. Section~\ref{sec:applications} gives the applications stated in Section~\ref{sec:intro-applications}.

\subsubsection*{Declaration on chronology of ideas and the use of AI}

These results were found in a collaboration started in June 2026 between the author and various versions of ChatGPT,
to which both the author and the AI contributed significant ideas. Since finding the first version of the proof, 
I have devoted significant effort towards simplifying it and improving its exposition and motivation.
I am making it available now, as a hexagonmath preprint today by Zhou \cite{z}
has a proof that is essentially the same as the first version of my proof
(it looks shorter than my paper, but is in fact 
a compressed version of a more complicated argument).
In the spirit of cooperative academic progress, I allow ChatGPT to train on my chats, 
so it is possible that our results may be subsequently obtained from minimal prompting.

\subsubsection*{Acknowledgements}
Thanks to Peter van Hintum for interesting discussions on an unrelated combinatorial approach
to the conjecture (unfortunately we couldn't make it work, hence the algebraic proof).

\section{Motivation for the proof}\label{sec:motivation}
Our starting point is Yu's proof \cite{yu} for $p=3$. We first show how his results imply Theorem~\ref{thm:ann} in this case. We then examine a step in his proof that suggests an approach for arbitrary primes. We develop this approach into an outline of our proof, leaving the main difficulties to Sections~\ref{sec:complex} and~\ref{sec:dimension-reduction}.

\subsection{Minimum supports}
For $F\le V$ write $E_F=\{e\in E:v_e\in F\}$. We first relate $r(E)$ to the number of vectors outside each subspace. 
Applying Edmonds' matroid union theorem \cite[Section~7]{edmonds} to $2(p-1)$ copies of the vector matroid on $E$ gives
\[
 r(E)=\min_{J\subseteq E}\bigl(|E\setminus J|+2(p-1)\dim\Span\{v_e:e\in J\}\bigr).
\]
For $F=\Span\{v_e:e\in J\}$, replacing $J$ by $E_F$ preserves the span and can only decrease $|E\setminus J|$. Conversely, for every $F\le V$ the vectors indexed by $E_F$ span a space of dimension at most $\dim F$. Thus
\begin{equation}\label{eq:rankmin}
 r(E)=\min_{F\le V}\bigl(|E\setminus E_F|+2(p-1)\dim F\bigr).
\end{equation}

The notion of support plays a crucial role in Yu's proof.
We now relate \eqref{eq:rankmin} to the supports of the linear forms in Theorem~\ref{thm:ann}. 
Put $U=u(V^*)$, $t=\dim U$ and $U_K=K\otimes_{\F}U\le A_K(E)_1$. 
For $L=\sum_e c_ex_e$ write $\operatorname{supp}(L)=\{e:c_e\ne0\}$. For any subspace $T\le A_K(E)_1$ put
\[
 \operatorname{supp}(T)=\bigcup_{L\in T}\operatorname{supp}(L),\qquad
 m_i(T)=\min_{\substack{B\le T\\\dim B=i}}|\operatorname{supp}(B)|
 \quad(0\le i\le\dim T),
\]
\[
 \Ann_d(T)=\{z\in A_K(E)_d:Lz=0\ \forall L\in T\}.
\]
To prove Theorem~\ref{thm:ann} it suffices to show that $2d<r(E)$ implies $\Ann_d(U_K)=0$, since $A(E)_d$ embeds in $A_K(E)_d$ and $U$ spans $U_K$ over $K$.
We will deduce Theorem~\ref{thm:ann} for $p=3$ from the next two lemmas and \cite[Theorem~7]{yu}, then prove the lemmas at the end of this subsection.

\begin{lemma}\label{lem:minsupports}
For every field $K$ of characteristic $p$,
\[
 r(E)=\min_{0\le i\le t}\bigl(m_i(U_K)+2(p-1)(t-i)\bigr).
\]
In particular, $2d<r(E)$ if and only if
\begin{equation}\label{eq:minsupports}
 m_i(U_K)>2d-2(p-1)(t-i)\qquad \text{for all } 0\le i\le t.
\end{equation}
\end{lemma}

To apply \cite[Theorem~7(B)]{yu} in characteristic three we need only $s=\lfloor d/2\rfloor+1$ independent equations. The next lemma selects them with the required supports.

\begin{lemma}\label{lem:selection}
Suppose $K$ is an infinite field of characteristic $p$ and $d,s,k$ are integers with $0\le 2d<r(E)$ and
$d=(p-1)(s-1)+k$ with $0\le k<p-1$. There is an $s$-dimensional subspace $S\le U_K$ such that
\begin{equation}\label{eq:yu-selection}
 m_i(S)\ge m_{t-s+i}(U_K)\ge 2(p-1)(i-1)+2k+1
 \qquad \text{for all } 1\le i\le s.
\end{equation}
\end{lemma}

We use \cite[Theorem~7(B)]{yu} in the following form. Over an infinite field $K$ of characteristic three, if $S\le A_K(E)_1$ has basis $L_1,\ldots,L_s$, $s\ge1$, and $k$ is a nonnegative integer, then
\begin{equation}\label{eq:yu-ann}
 \begin{gathered}
 m_i(S)\ge4i-3+2k\quad(1\le i\le s)\\
 \Longrightarrow\quad
 \Ann_{2s-2+k}(S)=L_1^2\cdots L_s^2 A_K(E)_{k-2}.
 \end{gathered}
\end{equation}
In writing \eqref{eq:yu-ann} we used the fact that products of $2s$ forms in $S$ span $K L_1^2\cdots L_s^2$, since $L_i^3=0$ by \eqref{eq:nilpotence}.

\begin{proof}[Proof of Theorem~\ref{thm:ann} for $p=3$]
Suppose $2d<r(E)$ and choose an infinite extension $K$ of $\mathbb F_3$. Write $d=2s-2+k$ with $k\in\{0,1\}$. By Lemma~\ref{lem:selection} there is an $s$-dimensional $S\le U_K$ with $m_i(S)\ge4i-3+2k$ for $1\le i\le s$. For a basis $L_1,\ldots,L_s$ of $S$, \eqref{eq:yu-ann} gives
\[
 \Ann_d(U_K)\subseteq\Ann_d(S)=L_1^2\cdots L_s^2 A_K(E)_{k-2}=0.\qedhere
\]
\end{proof}

\begin{proof}[Proof of Lemma~\ref{lem:minsupports}]
For $J\subseteq E$, restriction to the coordinates outside $J$ gives
\begin{equation}\label{eq:restriction-rank}
 \dim_K\bigl(U_K\cap\Span_K\{x_e:e\in J\}\bigr)
 =t-\dim_{\F}\Span\{v_e:e\notin J\}.
\end{equation}
Indeed, the restriction has image the row space of the matrix with columns $v_e$ for $e\notin J$, and its rank is unchanged by extension of scalars.

We may restrict the minimum in \eqref{eq:rankmin} to $F\le\Span\{v_e:e\in E\}$ by intersecting $F$ with this span, which has dimension $t$. If $\dim F=t-i$, taking $J=E\setminus E_F$ in \eqref{eq:restriction-rank} gives $m_i(U_K)\le |E\setminus E_F|$. Conversely, choose $B\le U_K$ with $\dim B=i$ and $|\operatorname{supp}(B)|=m_i(U_K)$. Taking $J=\operatorname{supp}(B)$ in \eqref{eq:restriction-rank} gives
\[
 \dim_{\F}\Span\{v_e:e\notin J\}\le t-i.
\]
Extend this span to a subspace $F$ of dimension $t-i$ in $\Span\{v_e:e\in E\}$. Then $E\setminus E_F\subseteq J$, so the minimum of $|E\setminus E_F|$ for $\dim F=t-i$ is $m_i(U_K)$. Substitution in \eqref{eq:rankmin} proves the lemma.
\end{proof}

\begin{proof}[Proof of Lemma~\ref{lem:selection}]
We have $1\le s\le t$ since $2d<r(E)\le2(p-1)t$. The sequence $m_i(U_K)$ is strictly increasing. Indeed, choose $B\le U_K$ with $\dim B=i\ge1$ and $|\operatorname{supp}(B)|=m_i(U_K)$. For $e\in\operatorname{supp}(B)$ the subspace $\{L\in B:[x_e]L=0\}$ has dimension $i-1$ and support of size at most $m_i(U_K)-1$. The proof of \cite[Lemma~6]{yu} works over any infinite field. Applying the lemma to the sequence $(m_i(U_K))_{i=1}^t$ gives $S\le U_K$ of dimension $s$ with $m_i(S)\ge m_{t-s+i}(U_K)$ for $1\le i\le s$. By \eqref{eq:minsupports},
\[
 m_{t-s+i}(U_K)\ge 2d-2(p-1)(s-i)+1=2(p-1)(i-1)+2k+1,
\]
proving \eqref{eq:yu-selection}.
\end{proof}

\subsection{Solving one equation}
We examine the first step in the proof of \eqref{eq:yu-ann} for two forms over an infinite field $K$ of characteristic three. Suppose $\dim S=2$ and $d\ge2$. The hypotheses of \cite[Theorem~7(B)]{yu} are
\[
 m_1(S)\ge 2d-3,\qquad m_2(S)\ge 2d+1.
\]
By \cite[Lemma~6]{yu} we can choose a basis $L,M$ of $S$ with $|\operatorname{supp}(L)|\ge 2d+1$. We claim that for $z\in A_K(E)_d$,
\begin{equation}\label{eq:twoforms}
 Lz=Mz=0
 \quad\Longleftrightarrow\quad
 \begin{gathered}
 z=L^2h,\qquad Mh=Lc\\
 \text{for some } h,c\in A_K(E)_{d-2}.
 \end{gathered}
\end{equation}
Indeed, by \cite[Theorem~5(1)]{yu},
\[
 2d<|\operatorname{supp}(L)|\quad\Longrightarrow\quad
 \ker(L:A_K(E)_d\to A_K(E)_{d+1})=L^2 A_K(E)_{d-2}.
\]
Thus $Lz=0$ gives $z=L^2h$. The equation $Mz=0$ now reads $L^2Mh=0$. By \cite[Theorem~5(2)]{yu},
\[
 2r+1<|\operatorname{supp}(L)|\quad\Longrightarrow\quad
 \ker(L^2:A_K(E)_r\to A_K(E)_{r+2})=L A_K(E)_{r-1}.
\]
Taking $r=d-1$ gives $Mh=Lc$, since $2(d-1)+1<|\operatorname{supp}(L)|$. Conversely, $z=L^2h$ and $Mh=Lc$ give $Lz=L^3h=0$ and $Mz=L^3c=0$.

For $d=2$, the coefficients $h,c$ in \eqref{eq:twoforms} are scalars, so independence of $L,M$ gives $h=c=0$ and hence $z=0$. For larger $d$, it would suffice to modify $h$, preserving $z=L^2h$, so that $Mh=0$. Indeed, since $|\operatorname{supp}(M)|\ge 2d-3>2(d-2)$, another application of \cite[Theorem~5(1)]{yu} would give $h=M^2b$ with $b\in A_K(E)_{d-4}$, proving $z=L^2M^2b$ as in \eqref{eq:yu-ann}. The difficulty is that \eqref{eq:twoforms} gives only $Mh=Lc$.

For Theorem~\ref{thm:ann} we pursue a different approach. We solve $Lz=0$ for one linear combination $L$ of the $u_i$ and use all the equations $u_i z=0$ to obtain $u_i h=Lb_i$ with the \emph{same} $L$ for every $i$. For arbitrary $p$ this uses the cases $j=1,p-1$ of the following generalization of \cite[Theorem~5]{yu}, proved in Section~\ref{sec:powerproof}.

\begin{lemma}\label{lem:powers}
Let $K$ be a field of characteristic $p$ and $L\in A_K(E)_1$. For $d\in\mathbb Z$ and $1\le j<p$,
\begin{equation}\label{eq:powers}
 2d+j-1<|\operatorname{supp}(L)|\quad\Longrightarrow\quad
 \ker(L^j:A_K(E)_d\to A_K(E)_{d+j})=L^{p-j}A_K(E)_{d-p+j}.
\end{equation}
\end{lemma}

Let $z\in A(E)_d$ satisfy $u_i z=0$ for every $i\in[n]$, and suppose $2d<r(E)$. Assume for now that $L\in U_K$ satisfies $2d<|\operatorname{supp}(L)|$. We will construct such an $L$ in Section~\ref{sec:parameters}. Since $Lz=0$, Lemma~\ref{lem:powers} gives $z=L^{p-1}h$ with $h\in A_K(E)_{d-p+1}$. Now
\[
 L^{p-1}u_i h=u_i z=0,\qquad
 2(d-p+2)+p-2=2d-p+2\le 2d<|\operatorname{supp}(L)|.
\]
Thus Lemma~\ref{lem:powers} with $j=p-1$ gives $u_i h=Lb_i$ with $b_i\in A_K(E)_{d-p+1}$ for each $i$. Eliminating $h$ gives
\begin{equation}\label{eq:compatibility}
 L(u_i b_j-u_j b_i)=u_i u_j h-u_j u_i h=0\qquad(1\le i<j\le n).
\end{equation}
To repeat the argument with the family $(u_i b_j-u_j b_i)_{i<j}$ in place of $z$, we need the analogue of the equations $u_i z=0$ for this family.

\subsection{Solving the auxiliary system}
We express the equations for $z$ and the relations between the coefficients in \eqref{eq:compatibility} using the same operator. With tensor products over $\F$, put
\[
 \cK=A(E)\otimes\bigwedge V,\qquad
 \xi=\sum_{i=1}^n u_i a_i=\sum_{e\in E}x_ev_e,\qquad
 Df=\xi\wedge f.
\]
We have $D^2=0$ since $\xi\wedge\xi=0$. We extend $D$ by linearity whenever we extend scalars. For $z\in A(E)_d$, identified with an element of exterior degree zero, $Dz=\sum_i(u_i z)a_i$. As $L\in U_K$, we have
\begin{equation}\label{eq:simultaneous}
 z\in\Ann_d(U)
 \quad\Longleftrightarrow\quad Dz=0
 \quad\Longleftrightarrow\quad Lz=Dz=0.
\end{equation}
With $b_i$ chosen so that $u_i h=Lb_i$, define $k=\sum_i b_i a_i$ in $K\otimes\cK$. Then $Dh=Lk$. Writing $b_{ij}=u_i b_j-u_j b_i$, we have
\[
 Dk=\sum_{i<j}b_{ij}a_i\wedge a_j,\qquad LDk=0
\]
by \eqref{eq:compatibility}. The analogue of $Dz=0$ is $D(Dk)=0$. In coordinates this says
\[
 u_i b_{j\ell}-u_j b_{i\ell}+u_\ell b_{ij}=0\qquad (i<j<\ell).
\]

In Section~\ref{sec:parameters} we will take $L=\sum_i s_i u_i$ with indeterminates $s_i$. If we could choose $h$ polynomial in the $s_i$, setting all $s_i=0$ in $z=L^{p-1}h$ would give $z=0$. To remove denominators we will use the freedom to modify a pair $(f,g)$ satisfying $Lf=Dg$, such as $(k,h)$. For any $b\in K\otimes\cK$, the pair $(f+L^{p-1}b,g-Db)$ still satisfies this equation, since $L^p=D^2=0$. Moreover,
\[
 D(f+L^{p-1}b)+L^{p-1}(g-Db)=Df+L^{p-1}g.
\]
This suggests allowing a term $Df$ in our expression for $z$. A polynomial solution will still give $z=0$ by specialization, as $Df$ has no component of exterior degree zero.

\begin{lemma}\label{lem:auxiliary}
Let $K$ be a field of characteristic $p$ and $L\in A_K(E)_1$ with $2d<|\operatorname{supp}(L)|$. If $z\in A_K(E)_d$ satisfies $Lz=Dz=0$, then there exist $f,g\in K\otimes\cK$ such that
\begin{equation}\label{eq:preimage}
 z=Df+L^{p-1}g,\qquad Lf=Dg.
\end{equation}
\end{lemma}

\begin{proof}
Suppose we have $z=L^{p-1}h$ and $Dh=Lk$ with $h,k$ of exterior degrees zero and one respectively. Then $(k,h)$ satisfies \eqref{eq:preimage} with $z+Dk$ in place of $z$. It remains to solve \eqref{eq:preimage} for $-Dk$ in exterior degree two and add the solution to $(k,h)$.

Starting with $z_0=z$, we iterate
\begin{equation}\label{eq:step}
 z_i=L^{p-1}h_i,\qquad Dh_i=Lk_i,\qquad z_{i+1}=-Dk_i.
\end{equation}
Suppose $Lz_i=Dz_i=0$ and $z_i\in A_K(E)_{d_i}\otimes\bigwedge^{2i} V$ with $d_i\le d$, where $d_0=d$. Apply \eqref{eq:powers} with $j=1$ to the coefficients of $z_i$ in a basis of $\bigwedge^{2i}V$ to obtain $h_i$. Then $L^{p-1}Dh_i=Dz_i=0$. As
\[
 2(d_i-p+2)+p-2\le 2d<|\operatorname{supp}(L)|,
\]
we can apply \eqref{eq:powers} with $j=p-1$ to the coefficients of $Dh_i$ to obtain $k_i$. Both $h_i$ and $k_i$ have degree $d_i-p+1$ in the $x_e$, with exterior degrees $2i$ and $2i+1$ respectively. Thus
\[
 Lz_{i+1}=-D(Lk_i)=-D^2h_i=0,\qquad Dz_{i+1}=-D^2k_i=0.
\]
The degree in the $x_e$ is now $d_{i+1}=d_i-(p-2)$ and the exterior degree is $2i+2$. We reach $z_m=0$ after finitely many steps, since $\bigwedge^{2m}V=0$ for $2m>n$. Summing $z_i-z_{i+1}=Dk_i+L^{p-1}h_i$ and $Lk_i=Dh_i$ gives \eqref{eq:preimage} with
\[
 f=\sum_{i=0}^{m-1}k_i,\qquad g=\sum_{i=0}^{m-1}h_i.\qedhere
\]
\end{proof}

We can describe the corrections to both coordinates at once. Write \eqref{eq:preimage} as $T_L(f,g)=(z,0)$, where
\begin{equation}\label{eq:pair}
 T_L(f,g)=(Df+L^{p-1}g,\ Lf-Dg).
\end{equation}
We will also use \eqref{eq:pair} over a commutative $\F$-algebra $R$. For any $\F$-linear map $\nu:V\to R$ we put $u(\nu)=\sum_e\nu(v_e)x_e\in R\otimes A(E)_1$. For $L\in R\otimes A(E)_1$, \eqref{eq:pair} defines an $R$-linear operator on $R\otimes(\cK\oplus\cK)$. The calculation in \eqref{eq:nilpotence} still gives $L^p=0$. Since $D^2=0$ and $DL=LD$, we have $T_L^2=0$. Thus we may add $T_L(a,b)$ to a solution for any $a,b\in R\otimes\cK$. For $a=0$ this gives the change $(f,g)\mapsto(f+L^{p-1}b,g-Db)$.

\subsection{Polynomial solutions}\label{sec:parameters}
\paragraph{Specialization.}
We now choose $K$ to be the field of fractions of a polynomial ring. For indeterminates $s_1,\ldots,s_n$ let
\[
 P=\F[s_1,\ldots,s_n],\qquad K=\operatorname{Frac}(P)=\F(s_1,\ldots,s_n).
\]
Take the $P$-valued linear functional $\lambda=\sum_i s_i\lambda_i$ on $V$ and put
\begin{equation}\label{eq:generic}
 L=u(\lambda)=\sum_i s_i u_i=\sum_{e\in E}\lambda(v_e)x_e.
\end{equation}
As $\lambda(v_e)$ is a nonzero polynomial whenever $v_e\ne0$, we have
\[
 \operatorname{supp}(L)=\{e:v_e\ne0\},\qquad
 |\operatorname{supp}(L)|\ge r(E)
\]
by \eqref{eq:rankmin} with $F=\{0\}$. For $z\in\Ann_d(U)$ with $2d<r(E)$, Lemma~\ref{lem:auxiliary} therefore gives $T_L(f,g)=(z,0)$ over the field $K$ of rational functions.

\emph{It suffices to find a solution with polynomial coefficients.} Indeed, if $f,g\in P\otimes\cK$, setting $s_1=\cdots=s_n=0$ in \eqref{eq:preimage} gives $z=Df(0)$. Taking the component of exterior degree zero gives $z=0$. By \eqref{eq:simultaneous}, we already know that $T_L(z,0)=0$. Our task is to show that each such $(z,0)$ in the kernel of $T_L$ belongs to its image over $P$.

\paragraph{Removing denominators.}
Multiplying the rational solution by a common denominator $Q\in P\setminus\{0\}$ gives a polynomial pair $c=(Qf,Qg)$ with
\[
 T_L c=Q(z,0).
\]
The following example shows why the strict inequality $2d<r(E)$ matters when passing from $Q(z,0)$ to $(z,0)$.

\begin{example}\label{ex:denominators}
At $2d=r(E)$ there can be a rational solution with no polynomial solution. Take $p=3$ and let $E$ consist of six copies of $a_1$ and two copies of $a_2$ for a basis $a_1,a_2$ of $V$. Write $P=\mathbb F_3[s,t]$. Then
\[
 u_1=x_1+\cdots+x_6,\qquad u_2=x_7+x_8,\qquad L=su_1+tu_2.
\]
Here $m_1(U)=2$ and $m_2(U)=8$, so Lemma~\ref{lem:minsupports} gives $r(E)=6$. Put $h=x_7-x_8$ and $z=u_1^2h$. Since $u_1^3=u_2h=0$, we have $u_1z=u_2z=0$. Also $[x_1x_2x_7]z=2$, so $0\ne z\in\Ann_3(U)$ even though $2\cdot3<|\operatorname{supp}(L)|$.

As $L^2h=s^2z$, $Dh=u_1h a_1$ and $D(ha_1)=0$, we obtain
\begin{equation}\label{eq:examplefactor}
 T_L(ha_1,sh)=s^3(z,0).
\end{equation}
Dividing by $s^3$ gives a rational solution of \eqref{eq:preimage}. At $s=0$ the support of $L$ drops from eight to two. A polynomial solution would give $z\in u_2^2 A(E)[t]$ on setting $s=0$ and taking exterior degree zero. This contradicts $[x_1x_2x_7]z=2$, since $u_2^2=2x_7x_8$.
\end{example}

Lemma~\ref{lem:proper} will give a choice of $c$ for which $Q$ is a product of linear forms. To remove one such factor $y$, write $Q=yQ'$. We seek to modify $c$ without changing $T_Lc$, so that both coordinates of $c$ become divisible by $y$. As $T_L^2=0$, we may subtract $T_Lb$ from $c$. Writing bars for reduction modulo $y$, we therefore wish to solve
\[
 T_{\bar L}\bar b=\bar c.
\]
The necessary condition $T_{\bar L}\bar c=0$ holds since $T_Lc=yQ'(z,0)$. Given a solution $\bar b$, choose polynomial representatives for its coefficients to form a pair $b$ over $P$. Then $c-T_Lb=yc'$ for a polynomial pair $c'$, and
\begin{equation}\label{eq:cancel}
 yT_Lc'=T_L(c-T_Lb)=yQ'(z,0).
\end{equation}
Multiplication by $y$ is injective on the free $P$-module of pairs, so $T_Lc'=Q'(z,0)$.

Both coordinates of $\bar c$ can be nonzero and each can involve several exterior degrees. Thus to remove $y$ we want
\[
 \ker T_{\bar L}=\operatorname{im}T_{\bar L}
\]
in a suitable range of degrees. We will prove the corresponding assertion over $P$ and after imposing any number of linear conditions on the parameters.

\paragraph{The vanishing theorem.}
We seek a weight that $T_L$ increases by a fixed amount. We give $(z,0)$ weight $2d$, the quantity compared with $r(E)$. Give an element of degree $r$ in the $x_e$ and exterior degree $j$ weight $2r+\alpha j$, with an additional $\beta$ in the second coordinate. The parameters have weight zero. In \eqref{eq:pair}, the terms $Df$ and $Dg$ increase weight by $2+\alpha$. For $Lf$ we must add the shift $\beta$ and for $L^{p-1}g$ we must subtract it. Thus we require
\[
 2+\alpha=2+\beta=2(p-1)-\beta.
\]
This gives $\alpha=\beta=p-2$, with common increment $p$. Accordingly we give
\begin{equation}\label{eq:weights}
 A(E)_r\otimes\bigwedge^j V\quad\text{weight}\quad 2r+(p-2)j
\end{equation}
and for any space $C$ graded by weight we put
\begin{equation}\label{eq:pairweight}
 (C\oplus C)_W=C_W\oplus C_{W-p+2}.
\end{equation}
In particular, each $z_i$ in \eqref{eq:step} has weight $2d_i+2i(p-2)=2d$, and each $(k_i,h_i)$ has weight $2d-p$.

For a graded space $C$ and an operator $\delta$ with $\delta^2=0$ and $\delta C_W\subseteq C_{W+p}$, we wish to express the equality
\[
 \ker(\delta:C_W\to C_{W+p})=\delta C_{W-p}.
\]
We write this as $H_W(C,\delta)=0$, where
\begin{equation}\label{eq:Hweight}
 H_W(C,\delta)=\frac{\ker(\delta:C_W\to C_{W+p})}{\delta C_{W-p}}.
\end{equation}
In standard terminology, the elements of the numerator are \emph{cycles}, those of the denominator are \emph{boundaries}, and $H_W(C,\delta)$ is the \emph{cohomology} of $C$ in weight $W$. We use the terms cycle and boundary and write $[c]$ for the class of a cycle $c$ in \eqref{eq:Hweight}. We otherwise avoid cohomological terminology and need no results from cohomology theory.

In \eqref{eq:cancel} we may take $c$ of weight $2d-p$ by retaining only this component, since $Q(z,0)$ has weight $2d$. We can make $c-T_Lb$ divisible by $y$ exactly when $[\bar c]=0$. Thus to cancel a factor $y$ at weight $2d$, it suffices to prove that
\[
 H_{2d-p}\bigl((P/(y))\otimes(\cK\oplus\cK),T_{\bar L}\bigr)=0.
\]
The auxiliary problem has weight $2d-p$ and one additional linear condition on the parameters.

For any $d\ge0$, the specialization argument gives an injection
\begin{equation}\label{eq:anninjection}
 \Ann_d(U)\hookrightarrow H_{2d}\bigl(P\otimes(\cK\oplus\cK),T_L\bigr),
 \qquad z\longmapsto[(z,0)].
\end{equation}
By \eqref{eq:simultaneous}, $(z,0)$ is a cycle, and setting all $s_i=0$ shows that it can be a boundary only if $z=0$. Thus Theorem~\ref{thm:ann} follows from
\begin{equation}\label{eq:polygoal}
 H_W\bigl(P\otimes(\cK\oplus\cK),T_L\bigr)=0\qquad(W<r(E)).
\end{equation}

This completes the outline. In Section~\ref{sec:complex} we prove \eqref{eq:polygoal} together with its analogues after imposing linear conditions on the parameters. We first return to the proof of Lemma~\ref{lem:powers}.

\subsection{Powers of a linear form}\label{sec:powerproof}
Deleting one variable from $L$ in the equation $L^jf=0$ leads to two equations with exponents $j-1$ and $j+1$. Thus the cases $j=1,p-1$ needed in \eqref{eq:step} lead us to consider all $1\le j<p$.

\begin{proof}[Proof of Lemma~\ref{lem:powers}]
By \eqref{eq:nilpotence}, $L^{p-j}A_K(E)_{d-p+j}\subseteq\ker(L^j:A_K(E)_d\to A_K(E)_{d+j})$. For $j=0,p$ the equality in \eqref{eq:powers} holds in every degree, since $L^0=1$ and $L^p=0$.

We prove $\ker(L^j:A_K(E)_d\to A_K(E)_{d+j})\subseteq L^{p-j}A_K(E)_{d-p+j}$ by induction on $a=|\operatorname{supp}(L)|$ for all $1\le j<p$ and $d$ with $2d+j-1<a$. For $d<0$ we have $A_K(E)_d=0$. Thus we may assume $d\ge0$, which forces $a\ge1$. Choose a nonzero term $x=c_ex_e$ of $L$, put $E'=E\setminus\{e\}$ and write $L=R+x$ with $R\in A_K(E')_1$. For $f\in A_K(E)_d$ with $L^jf=0$ write $f=g+xh$ with $g\in A_K(E')_d$ and $h\in A_K(E')_{d-1}$. As $x^2=0$,
\[
 0=L^jf=R^jg+xR^{j-1}(jg+Rh).
\]
Since $A_K(E)=A_K(E')\oplus xA_K(E')$, we have $R^jg=0$ and $R^{j-1}(jg+Rh)=0$. As $R^j(jg+Rh)=jR^jg+R^{j+1}h$, we obtain
\begin{equation}\label{eq:neighbours}
 R^{j-1}(jg+Rh)=0,\qquad R^{j+1}h=0.
\end{equation}
For $p=3$, \eqref{eq:neighbours} recovers the two induction steps in \cite[Theorem~5]{yu}. For $j=1$ we have $g=-Rh$ and $R^2h=0$, and for $j=2$ we have $R(g-Rh)=0$ and $R^3=0$.

For general $p$, the quantity $2d+j-1$ decreases by one in each equation of \eqref{eq:neighbours}, since
\[
 2d+(j-1)-1=2(d-1)+(j+1)-1=2d+j-2<a-1=|\operatorname{supp}(R)|.
\]
By induction, including the cases of exponents $0$ and $p$, we can write
\[
 jg+Rh=R^{p-j+1}b,\qquad h=R^{p-j-1}c,\qquad
 b\in A_K(E')_{d-p+j-1},\quad c\in A_K(E')_{d-p+j}.
\]
As $L^{p-j}=R^{p-j}-jxR^{p-j-1}$, we obtain
\[
 jf=R^{p-j+1}b-R^{p-j}c+jxR^{p-j-1}c
    =L^{p-j}\bigl((R+jx)b-c\bigr).
\]
Since $j\ne0$ in $K$, this gives $f\in L^{p-j}A_K(E)_{d-p+j}$.
\end{proof}

\section{The weighted vanishing theorem}\label{sec:complex}
We now state the strengthening of Theorem~\ref{thm:ann} suggested in the previous section. We prove it by induction using two lemmas. The first concerns the effect of setting one parameter equal to zero. The second, proved in Section~\ref{sec:dimension-reduction}, allows us to apply the induction hypothesis in a smaller dimension.

\subsection{Restricting the functional}
The factors we remove by \eqref{eq:cancel} have the form $\lambda(v)$ for $v\in V$. Removing such a factor requires solving an equation subject to $\lambda(v)=0$. We therefore consider all restrictions $\lambda|_F=0$ with $F\le V$.

For $F\le V$ put
\[
 P_F=P/(\lambda(v):v\in F)
\]
and write $\lambda_F:V\to P_F$ for the composition of $\lambda$ with the quotient map. If $w_1,\ldots,w_n$ is a basis of $V$ with $w_1,\ldots,w_m$ a basis of $F$, the change of variables from the $s_i$ to the $\lambda(w_i)$ is invertible. Hence
\begin{equation}\label{eq:polycoordinates}
 P_F=\F[\lambda_F(w_{m+1}),\ldots,\lambda_F(w_n)]
\end{equation}
is a polynomial ring in $n-m$ indeterminates. For $v=\sum_i b_iw_i$ we have $\lambda_F(v)=\sum_{i>m}b_i\lambda_F(w_i)$, so $\lambda_F(v)=0$ if and only if $v\in F$. Thus
\begin{equation}\label{eq:support}
 L_F=u(\lambda_F)=\sum_{e\notin E_F}\lambda_F(v_e)x_e,\qquad
 \operatorname{supp}(L_F)=E\setminus E_F
 =\bigcup_{\nu\in V^*:\,\nu|_F=0}\operatorname{supp}(u(\nu)).
\end{equation}
The last equality holds since for every $v\notin F$ there is some $\nu\in V^*$ with $\nu|_F=0$ and $\nu(v)\ne0$.

Write
\begin{equation}\label{eq:restricted}
 \cM_F=P_F\otimes(\cK\oplus\cK),\qquad
 T_F=T_{L_F},\qquad T_F(f,g)=(Df+L_F^{p-1}g,\ L_F f-Dg).
\end{equation}
All coefficients in $P_F$ have weight zero. As in \eqref{eq:pair}, $T_F^2=0$ and $T_F$ increases weight by $p$. The $P_F$-linearity of $T_F$ makes $H_W(\cM_F,T_F)$ a $P_F$-module with $a[c]=[ac]$ for $a\in P_F$. For $F=\{0\}$ we recover \eqref{eq:generic}, and for $F=V$ we have $P_V=\F$ and $T_V(f,g)=(Df,-Dg)$.

Suppose $F<V$ and $v\notin F$. Put $G=F+\Span\{v\}$ and $y=\lambda_F(v)$. Since $P_G=P_F/(y)$, reduction modulo $y$ gives a map $\rho:\cM_F\to\cM_G$ with
\begin{equation}\label{eq:specialize}
 \ker\rho=y\cM_F,\qquad \rho T_F=T_G\rho.
\end{equation}
If $T_Fc=yz$ for $z\in(\cM_F)_W$ and $c\in(\cM_F)_{W-p}$, then $T_G\rho c=0$. To cancel $y$ as in \eqref{eq:cancel}, it suffices to have $H_{W-p}(\cM_G,T_G)=0$. This explains why we use the same bound on
\[
 (W-p)+p\dim G=W+p\dim F
\]
for all subspaces.

We first deduce Theorem~\ref{thm:ann} from the following theorem, which we prove in Section~\ref{sec:induction}.

\begin{theorem}\label{thm:weights}
For every $F\le V$ and $W\in\mathbb Z$,
\[
 H_W(\cM_F,T_F)=0\qquad\text{if}\qquad W+p\dim F<r(E).
\]
\end{theorem}

\begin{proof}[Proof of Theorem~\ref{thm:ann} from Theorem~\ref{thm:weights}]
Taking $F=\{0\}$ and $W=2d$ in Theorem~\ref{thm:weights}, we obtain
\[
 H_{2d}(\cM_{\{0\}},T_{\{0\}})=0\qquad(2d<r(E)).
\]
Thus $\Ann_d(U)=0$ for $2d<r(E)$ by \eqref{eq:anninjection}.
\end{proof}

For $F<V$, the weight bound in Theorem~\ref{thm:weights} comes from two contributions. Induction on the list $E_F$ in $F$, with all parameters set to zero, gives the bound $r(E_F)-p\dim F$. The remaining vectors contribute $|E\setminus E_F|$, the size of the support of $L_F$ in \eqref{eq:support}. Indeed, for $z\in\Ann_d(U)$, Lemma~\ref{lem:auxiliary} solves $T_F(f,g)=(z,0)$ over the field of fractions of $P_F$ when $2d<|E\setminus E_F|$. In Section~\ref{sec:dimension-reduction} we show how to add these contributions. They suffice because
\begin{equation}\label{eq:restriction}
 r(E)\le |E\setminus E_F|+r(E_F).
\end{equation}
To see this, choose disjoint independent sets $I_1,\ldots,I_{2(p-1)}\subseteq E$ with $\sum_j|I_j|=r(E)$. Then $\sum_j|I_j\setminus E_F|\le |E\setminus E_F|$ and $\sum_j|I_j\cap E_F|\le r(E_F)$.

In particular, the weights $W$ in Theorem~\ref{thm:weights} satisfy
\[
 W<r(E)-p\dim F\le |E\setminus E_F|+r(E_F)-p\dim F.
\]

\subsection{The induction}\label{sec:induction}
We will first deduce Theorem~\ref{thm:weights} from Lemmas~\ref{lem:parameter} and~\ref{lem:proper}. Fix $F<V$ and $v\notin F$, and put $G=F+\Span\{v\}$ and $y=\lambda_F(v)$ as in \eqref{eq:specialize}.

For a pair $c=(f,g)$ we count the second coordinate as having one extra exterior factor, since the shift $p-2$ in \eqref{eq:pairweight} is the weight of one exterior factor in \eqref{eq:weights}. Put
\begin{equation}\label{eq:height}
 \ell(c)=\max\{\deg_\wedge f,\ 1+\deg_\wedge g\},
\end{equation}
where $\deg_\wedge$ is the largest exterior degree of a nonzero component and $\deg_\wedge 0=-\infty$.

To cancel $y$ at $F$ we will use $H_{W-p}(\cM_G,T_G)=0$. We therefore start with $G=V$, where no parameters remain. In this case the weight bound will force $\ell(c)<n$. If $[c]\ne0$, we will restore the $n$ parameters one at a time, decreasing $\ell$ at every step while keeping the class nonzero. This will give a contradiction.

The next lemma, proved in Section~\ref{sec:specializing}, gives the two steps of restoring a parameter and cancelling a factor.

\begin{lemma}\label{lem:parameter}
Let $W\in\mathbb Z$.
\begin{enumerate}
\item[(i)] Suppose $H_{W-p}(\cM_F,T_F)=0$. For any cycle $c$ with $[c]\ne0$ in $H_{W-p}(\cM_G,T_G)$ there is a cycle $b$ with $[b]\ne0$ in $H_W(\cM_F,T_F)$ and $\ell(b)\le \ell(c)-1$.
\item[(ii)] If $H_{W-p}(\cM_G,T_G)=0$, multiplication by $y$ is injective on $H_W(\cM_F,T_F)$.
\end{enumerate}
\end{lemma}

To use Lemma~\ref{lem:parameter}(ii) we need to know which factors to cancel. Put
\begin{equation}\label{eq:product}
 q_F=\prod_{e\notin E_F}\lambda_F(v_e),
\end{equation}
with $q_F=1$ if $E_F=E$. We prove the following lemma in Section~\ref{sec:dimension-reduction}.

\begin{lemma}\label{lem:proper}
Let $F<V$ and suppose that Theorem~\ref{thm:weights} holds for the list $E_F$ in $F$. If $W+p\dim F<r(E)$, then for some integer $N\ge1$,
\[
 q_F^N H_W(\cM_F,T_F)=0.
\]
\end{lemma}

\begin{proof}[Proof of Theorem~\ref{thm:weights}]
We induct on $n$. If $n=0$, then $r(E)=0$ and the assertion holds since $(\cM_F)_W=0$ for $W<0$. Suppose $n\ge1$ and assume the theorem in smaller dimensions. We induct on
\[
 b=W+p\dim F<r(E),
\]
starting with $b<0$, when $W<0$. For each fixed $b\ge0$ we prove $H_{b-p\dim F}(\cM_F,T_F)=0$ in decreasing order of $\dim F$. In this order Lemma~\ref{lem:parameter}(ii) will let us cancel all the factors in Lemma~\ref{lem:proper}. We first need to handle $F=V$, where Lemma~\ref{lem:proper} does not apply.

\emph{The case $F=V$.} We have
\[
 W=b-pn<r(E)-pn\le(p-2)n.
\]
For $p=2$ this gives $W<0$. For $p>2$, any nonzero $c\in(\cM_V)_W$ satisfies $(p-2)\ell(c)\le W$ by \eqref{eq:weights} and \eqref{eq:pairweight}, so $\ell(c)\le n-1$. We will use Lemma~\ref{lem:parameter}(i) along a flag to decrease this bound $n$ times.

Put $F_j=\Span\{a_1,\ldots,a_j\}$ and $W_j=b-pj$ for $0\le j\le n$. Suppose a cycle $c_n$ has $[c_n]\ne0$ in $H_{W_n}(\cM_{F_n},T_{F_n})$. For $j=n,n-1,\ldots,1$ we have
\[
 H_{W_j}(\cM_{F_{j-1}},T_{F_{j-1}})=0
 \qquad\text{since}\qquad W_j+p\dim F_{j-1}=b-p<b.
\]
Apply Lemma~\ref{lem:parameter}(i) with $G=F_j$, $F=F_{j-1}$, $v=a_j$ and weight $W_{j-1}=W_j+p$. It gives successively cycles $c_{j-1}$ with
\[
 [c_{j-1}]\ne0\ \text{ in }\ H_{W_{j-1}}(\cM_{F_{j-1}},T_{F_{j-1}}),
 \qquad \ell(c_{j-1})\le \ell(c_j)-1.
\]
Thus $\ell(c_0)\le-1$, contradicting $c_0\ne0$.

\emph{The case $F<V$.} Put $W=b-p\dim F$. For every $v\notin F$, put $G=F+\Span\{v\}$. Then $(W-p)+p\dim G=b$ and $\dim G>\dim F$, so $H_{W-p}(\cM_G,T_G)=0$ by the induction at fixed $b$. By Lemma~\ref{lem:parameter}(ii), multiplication by $\lambda_F(v)$ is injective on $H_W(\cM_F,T_F)$. Thus every factor in \eqref{eq:product} acts injectively. By Lemma~\ref{lem:proper}, $q_F^N$ acts as zero for some $N\ge1$, giving $H_W(\cM_F,T_F)=0$.
\end{proof}

\subsection{Specializing one parameter}\label{sec:specializing}
We prove Lemma~\ref{lem:parameter}. Recall that $G=F+\Span\{v\}$ and $y=\lambda_F(v)$.
In \eqref{eq:polycoordinates} choose $w_{m+1}=v$. The variables $\lambda_F(w_i)$ for $i>m+1$ identify $P_G$ with a subring of $P_F$ and give $P_F=P_G[y]$. Thus $\rho$ in \eqref{eq:specialize} is evaluation at $y=0$, and we may view elements of $\cM_G$ as pairs in $\cM_F$ independent of $y$. Multiplication by $y$ is injective on the free $P_F$-module $\cM_F$.

For part~(i), given a nonzero cycle $c\in(\cM_G)_{W-p}$, we need to choose a lift $\widehat c$ such that
\[
 \rho\widehat c=c,\qquad \ell(T_F\widehat c/y)<\ell(c).
\]
The quotient is defined since $\rho T_F\widehat c=T_Gc=0$. We isolate this calculation in the following lemma, which we prove immediately after deducing Lemma~\ref{lem:parameter}.

\begin{lemma}\label{lem:lift}
Let $c\in(\cM_G)_{W-p}$ satisfy $T_Gc=0$. There exist $\widehat c\in(\cM_F)_{W-p}$ and $b\in(\cM_F)_W$ such that
\begin{equation}\label{eq:connecting}
 \rho\widehat c=c,\qquad T_F\widehat c=yb,\qquad \ell(b)\le\ell(c)-1.
\end{equation}
\end{lemma}

\begin{proof}[Proof of Lemma~\ref{lem:parameter}]
For (i), let $c\in(\cM_G)_{W-p}$ satisfy $T_Gc=0$ and $[c]\ne0$. Take $\widehat c,b$ as in Lemma~\ref{lem:lift}. Then $yT_Fb=T_F^2\widehat c=0$, so $T_Fb=0$. If $b=T_Fa$, then $T_F(\widehat c-ya)=0$. As $H_{W-p}(\cM_F,T_F)=0$, we could write $\widehat c-ya=T_Fd$. Applying $\rho$ would give $c=T_G\rho d$, contrary to $[c]\ne0$. Thus $[b]\ne0$ and \eqref{eq:connecting} gives $\ell(b)\le\ell(c)-1$.

For (ii), suppose $yz=T_F c$ for a cycle $z\in(\cM_F)_W$ and $c\in(\cM_F)_{W-p}$. Then $T_G\rho c=0$ by \eqref{eq:specialize}. As $H_{W-p}(\cM_G,T_G)=0$, we can write $\rho c=T_G a$ for $a\in(\cM_G)_{W-2p}$. Now $\rho(c-T_F a)=0$, so $c-T_F a=yd$ for $d\in(\cM_F)_{W-p}$. Applying $T_F$ gives $yz=yT_Fd$, whence $z=T_Fd$.
\end{proof}

\begin{proof}[Proof of Lemma~\ref{lem:lift}]
Write $c=(f,g)$ and let $\mu\in V^*$ be dual to $w_{m+1}=v$ in the basis used in \eqref{eq:polycoordinates}. Then $\lambda_F=\lambda_G+y\mu$ and $L_F=L_G+yu(\mu)$. Since $T_G(f,g)=0$, we have
\[
 T_F(f,g)=\bigl((L_F^{p-1}-L_G^{p-1})g,\ yu(\mu)f\bigr).
\]
Moving $g$ to the first coordinate lowers its contribution to \eqref{eq:height} by one, but moving $f$ to the second increases its contribution by one. We need to cancel the term $yu(\mu)f$.

For this purpose use contraction $\iota_\mu$ on the exterior factor, extended by $P_F\otimes A(E)$-linearity and determined by
\[
 \iota_\mu(1)=0,\qquad
 \iota_\mu(w\wedge\omega)=\mu(w)\omega-w\wedge\iota_\mu\omega.
\]
It lowers exterior degree by one. Applying the defining identity to $\xi\wedge f$ and using $\mu(\xi)=u(\mu)$ gives
\[
 D\iota_\mu f=u(\mu)f-\iota_\mu Df.
\]
Thus adding $y\iota_\mu f$ to $g$ replaces $yu(\mu)f$ in the second coordinate by $y\iota_\mu Df=-yL_G^{p-1}\iota_\mu g$. Choose
\[
 \widehat c=(f,g+y\iota_\mu f).
\]
We have $\rho\widehat c=c$ and $\widehat c$ has weight $W-p$, since contraction lowers weight by $p-2$, exactly the shift in \eqref{eq:pairweight}. Substituting in \eqref{eq:restricted} gives $T_F\widehat c=yb$ with
\begin{equation}\label{eq:lower}
 b=\left(\frac{L_F^{p-1}-L_G^{p-1}}{y}g+L_F^{p-1}\iota_\mu f,\ -L_G^{p-1}\iota_\mu g\right).
\end{equation}
As $L_F-L_G=yu(\mu)$, the quotient in \eqref{eq:lower} belongs to $P_F\otimes A(E)$, so $b\in(\cM_F)_W$. In the first coordinate of $b$ the exterior degree is at most $\max\{\deg_\wedge g,\deg_\wedge f-1\}$. In the second it is at most $\deg_\wedge g-1$. Thus $\ell(b)\le\ell(c)-1$ by \eqref{eq:height}.
\end{proof}

In Example~\ref{ex:denominators} take $F=\{0\}$, $v=a_1$ and $y=s$. We proved that $[(z,0)]\ne0$ in $H_6(\cM_F,T_F)$, while \eqref{eq:examplefactor} gives $s^3[(z,0)]=0$. Upon setting $s=0$ the pair $(ha_1,sh)$ gives the cycle $(ha_1,0)$ of weight $3$ for $G=\Span\{a_1\}$. It cannot be a boundary, since every pair of weight zero has the form $(a,0)$ with $a\in\mathbb F_3[t]$, and $T_G(a,0)=(a\xi,atu_2)$. Thus $H_3(\cM_G,T_G)\ne0$, precisely the obstruction to applying Lemma~\ref{lem:parameter}(ii).

\section{Reduction in dimension}\label{sec:dimension-reduction}
It remains to prove Lemma~\ref{lem:proper}. We separate the vectors lying in a proper subspace from those outside it. This lets us use induction inside the subspace and the result on powers of a linear form from Section~\ref{sec:powerproof} for the remaining vectors.

\subsection{Separating the variables}
Fix $F<V$ and suppose that Theorem~\ref{thm:weights} holds for the list $E_F$ in $F$. Put $S=E\setminus E_F$. By \eqref{eq:support},
\[
 L_F=\sum_{e\in S}\alpha_ex_e,\qquad
 \alpha_e=\lambda_F(v_e)\ne0\quad(e\in S).
\]
Thus $q_F=\prod_{e\in S}\alpha_e$. Retaining only the terms of $D$ indexed by $E_F$ gives
\begin{equation}\label{eq:separated}
 D'f=\Big(\sum_{e\in E_F}x_ev_e\Big)\wedge f,\qquad
 T'_F(f,g)=(D'f+L_F^{p-1}g,\ L_Ff-D'g).
\end{equation}
As in \eqref{eq:restricted}, $(T'_F)^2=0$ and $T'_F$ raises weight by $p$. Since $L_F$ and $D'$ involve disjoint sets of variables, their contributions $|S|$ and $r(E_F)-p\dim F$ to the weight bound will add. We prove the following lemma in Section~\ref{sec:coefficients}.

\begin{lemma}\label{lem:separate}
If $W<|S|+r(E_F)-p\dim F$, then $q_F H_W(\cM_F,T'_F)=0$.
\end{lemma}

\begin{proof}[Proof of Lemma~\ref{lem:proper} from Lemma~\ref{lem:separate}]
By \eqref{eq:restriction}, $W+p\dim F<r(E)\le |S|+r(E_F)$, so Lemma~\ref{lem:separate} applies. We will eliminate successive components of a $T_F$-cycle by solving equations for $T'_F$. For this we need a grading preserved by $D'$ and increased by $D-D'$. Each term of $D'$ adds one exterior factor and one variable indexed by $E_F$. Thus we give $x_I\omega$ with $\omega\in\bigwedge^j V$ the additional degree
\[
 k=j-|I\cap E_F|
\]
in either coordinate, with no shift. The coefficients in $P_F$ have degree zero. Both $D'$ and multiplication by $L_F$ preserve $k$, whereas $D-D'$ increases $j$ by one without changing $|I\cap E_F|$. Hence $T'_F$ preserves $k$ and $T_F-T'_F$ increases $k$ by one.

Let $c$ be a nonzero $T_F$-cycle of weight $W$, and let $c_k$ be its nonzero component of least additional degree. Taking degree $k$ in $T_Fc=0$ gives $T'_Fc_k=0$. By Lemma~\ref{lem:separate} there is a pair $b$ of weight $W-p$ with $T'_Fb=q_F c_k$. Since $T'_F$ preserves the additional degree, the component $b_k$ of $b$ of degree $k$ satisfies $T'_Fb_k=q_F c_k$. Thus
\[
 c'=q_F c-T_F b_k,\qquad T_Fc'=0,\qquad [c']=q_F[c]\ \text{ in } H_W(\cM_F,T_F),
\]
and every term of $c'$ has degree greater than $k$. Since $-|E_F|\le k\le n$, after at most $N=n+|E_F|+1$ steps the cycle is zero. Thus $q_F^N H_W(\cM_F,T_F)=0$.
\end{proof}

\subsection{Powers of a linear form with polynomial coefficients}\label{sec:coefficients}
To apply Lemma~\ref{lem:powers} to $L_F$, we rescale the variables. Multiplication by $q_F$ clears the resulting denominators. We prove the following lemma after deducing Lemma~\ref{lem:separate}.

\begin{lemma}\label{lem:rescale}
Suppose $1\le j<p$ and $2d+j-1<|S|$. If $f\in P_F\otimes A(S)_d$ satisfies $L_F^jf=0$, then
\[
 q_F f\in L_F^{p-j}\bigl(P_F\otimes A(S)_{d-p+j}\bigr).
\]
\end{lemma}

\begin{proof}[Proof of Lemma~\ref{lem:separate}]
\emph{The contribution from $E_F$.} Write
\[
 C=A(E_F)\otimes\bigwedge V,\qquad
 P_F\otimes\cK=(P_F\otimes A(S))\otimes C.
\]
Here $L_F$ acts on $P_F\otimes A(S)$ and $D'$ acts on $C$. We first show that
\begin{equation}\label{eq:smaller}
 H_w(C,D')=0\qquad\text{for }w<r(E_F)-p\dim F.
\end{equation}
Apply Theorem~\ref{thm:weights} to the list $E_F$ in $F$, taking the restricting subspace to be $F$ itself. This sets all parameters to zero, so the operator on pairs in $A(E_F)\otimes\bigwedge F$ is $(f,g)\mapsto(D'f,-D'g)$. For $w<r(E_F)-p\dim F$, if $f$ has weight $w$ and $D'f=0$, then $(f,0)$ is a boundary and hence $f=D'b$ for some $b$ of weight $w-p$. Now write $V=F\oplus Z$. In $\bigwedge V=\bigwedge F\otimes\bigwedge Z$, the operator $D'$ acts on the first factor. Each basis element of $\bigwedge^j Z$ gives a copy of $A(E_F)\otimes\bigwedge F$ with weights increased by $(p-2)j\ge0$. This proves \eqref{eq:smaller}.

In each weight space $C_w$, choose a basis of a complement of $\ker(D'|_{C_w})$. As $b$ ranges over these basis vectors for all $w$, the vectors $D'b$ form a basis of $\operatorname{im}D'$. Complete this to a basis of $\ker D'$ by adjoining vectors $a$, each in some $C_w$. Thus $C$ is a direct sum of spaces of the form
\[
 \F a\qquad\text{and}\qquad \Span\{b,D'b\}.
\]
Since $D'$ preserves each summand and $L_F$ acts on $P_F\otimes A(S)$, we may treat the summands separately.

\emph{One-dimensional summands.} For a summand $\F a$ with $a$ of weight $w$, \eqref{eq:smaller} gives $w\ge r(E_F)-p\dim F$, so $W-w<|S|$. By \eqref{eq:separated}, a $T'_F$-cycle $(fa,ga)$ of weight $W$ satisfies
\[
 L_F f=0,\qquad L_F^{p-1}g=0,
\]
since $D'a=0$. Taking degrees in the $x_e$, we have $2\deg f=W-w$ if $f\ne0$ and $2\deg g+p-2=W-w$ if $g\ne0$. Applying Lemma~\ref{lem:rescale} with $j=1,p-1$ gives
\[
 q_F f=L_F^{p-1}h,\qquad q_F g=L_F k,\qquad
 q_F(fa,ga)=T'_F(ka,ha),
\]
where $(ka,ha)$ has weight $W-p$.

\emph{Two-dimensional summands.} On a summand $\Span\{b,D'b\}$ write a $T'_F$-cycle of weight $W$ as
\[
 c=(fb+hD'b,\,gb+kD'b),\qquad f,g,h,k\in P_F\otimes A(S).
\]
Taking the coefficients of $D'b$ in the two coordinates of $T'_Fc=0$ gives
\[
 f+L_F^{p-1}k=0,\qquad L_Fh-g=0.
\]
Consequently
\[
 T'_F(hb,-kb)=(hD'b-L_F^{p-1}kb,\,L_Fhb+kD'b)=c.
\]
As $D'b$ has weight $p$ more than $b$, the pair $(hb,-kb)$ has weight $W-p$. Thus $c$ is a boundary. Together the two cases give $q_F H_W(\cM_F,T'_F)=0$.
\end{proof}

\begin{proof}[Proof of Lemma~\ref{lem:rescale}]
Put $L_*=\sum_{e\in S}x_e$ and let $B$ be the $P_F$-algebra endomorphism of $P_F\otimes A(S)$ defined by $B(x_e)=\alpha_e x_e$. For each $I\subseteq S$ we have
\[
 B(x_I)=\Big(\prod_{e\in I}\alpha_e\Big)x_I.
\]
Each product $\prod_{e\in I}\alpha_e$ is nonzero and divides $q_F$ in $P_F$. Thus $B$ is injective and we can write $q_F f=Bg$ for some $g\in P_F\otimes A(S)_d$. Since $B(L_*)=L_F$, we have $B(L_*^jg)=q_F L_F^jf=0$, so $L_*^jg=0$. Applying Lemma~\ref{lem:powers} to the coefficient of each monomial in the parameters gives $g=L_*^{p-j}h$ with $h\in P_F\otimes A(S)_{d-p+j}$. Hence $q_F f=L_F^{p-j}Bh$.
\end{proof}

\section{Applications}\label{sec:applications}
We deduce the two applications stated in Section~\ref{sec:intro-applications} from a bound on the size of the image of a Cartesian product under a linear map. We first apply the bound to representations with prescribed coefficients and to flows in graphs, then give its proof.

\subsection{Representations with prescribed coefficients}
For nonempty sets $A_e\subseteq\F$ indexed by a finite set $E$, the Cauchy--Davenport theorem bounds the size of $\sum_{e\in E}A_e$ from below in terms of the sizes of the $A_e$. Herdade, Kim and Kopparty \cite{hkk} consider the analogous problem for
\[
 L(X),\qquad X=\prod_{e\in E}A_e,\qquad L:\F^E\to V
\]
with $L$ linear. The addition map $L(a)=\sum_e a_e$ gives the sumset problem.

Write $v_e$ for the columns of $L$, so $La=\sum_e a_ev_e$. Put $k_e=|A_e|-1$ and form a list $E'$ by replacing each $v_e$ by $k_e$ labelled copies. Thus the labels in $E'$ are $(e,j)$ with $e\in E$ and $j\in[k_e]$. By \eqref{eq:rankmin},
\begin{equation}\label{eq:gridrank}
 r(E')=\min_{F\le V}\left(\sum_{e:v_e\notin F}k_e+2(p-1)\dim F\right).
\end{equation}
We prove the following bound in Section~\ref{sec:imageproof}.

\begin{theorem}\label{thm:linearimage}
Let $L:\F^E\to V$ be linear and $X=\prod_{e\in E}A_e$ with $\varnothing\ne A_e\subseteq\F$ for each $e$. Let $E'$ consist of $|A_e|-1$ labelled copies of column $e$ of $L$ for each $e\in E$. Then
\begin{equation}\label{eq:linearimage}
 |L(X)|\ge p^{\lceil r(E')/2\rceil/(p-1)}.
\end{equation}
\end{theorem}

Taking $F=V$ in \eqref{eq:gridrank} shows that $r(E')\le2(p-1)\dim V$, with equality if and only if
\begin{equation}\label{eq:gridfull}
 \sum_{e:v_e\notin F}k_e\ge2(p-1)\operatorname{codim}_V F\qquad\forall F\le V.
\end{equation}
Under \eqref{eq:gridfull}, Theorem~\ref{thm:linearimage} gives $|L(X)|\ge p^{\dim V}=|V|$, so $L(X)=V$.

For the addition map, $r(E')=\min\{\sum_e k_e,2(p-1)\}$, so \eqref{eq:linearimage} does not in general attain the classical Cauchy--Davenport bound $\min\{p,1+\sum_e k_e\}$.

\begin{proof}[Proof of Corollary~\ref{cor:lists}]
Let $L$ have columns $v_e$ for $e\in E$, so the set of representable vectors is $L(X)$. Since $k_e\ge\ell-1$ for each $e$, each of the $t$ disjoint bases in $E$ gives $\ell-1$ disjoint bases in $E'$. Thus
\[
 r(E')\ge n\min\{t(\ell-1),2(p-1)\}.
\]
By \eqref{eq:linearimage}, $|L(X)|\ge p^{n\min\{1,t(\ell-1)/(2(p-1))\}}$. If $t(\ell-1)\ge2(p-1)$ this gives $L(X)=V$.
\end{proof}

\subsection{List flows}
For a finite oriented multigraph with vertex set $N$ and edge set $E$, let $\mathbf e_v$ denote the coordinate vector of $v\in N$ in $\F^N$. For an edge $e$ from $u$ to $v$, put $v_e=\mathbf e_u-\mathbf e_v$. The boundary of a flow $f\in\F^E$ is $Bf=\sum_{e\in E}f_ev_e$, where $B$ is the incidence map.

\begin{proof}[Proof of Corollary~\ref{cor:listflows}]
Regard $B$ as a map from $\F^E$ to $V=\{\beta\in\F^N:\sum_{v\in N}\beta_v=0\}$. Put $X=\prod_{e\in E}A_e$ and $k_e=|A_e|-1$. We will verify \eqref{eq:gridfull} for $B$.

Fix $v_0\in N$. For $F\le V$, let $\mathcal P_F$ be the partition of $N$ into the level sets of the map
\[
 N\longrightarrow V/F,\qquad v\longmapsto \mathbf e_v-\mathbf e_{v_0}+F.
\]
Its image contains zero and spans $V/F$, since every $\beta\in V$ satisfies
\[
 \beta=\sum_{v\in N}\beta_v(\mathbf e_v-\mathbf e_{v_0}).
\]
Thus the image has at least $1+\dim(V/F)$ elements. Also, an edge from $u$ to $v$ crosses $\mathcal P_F$ exactly when $\mathbf e_u-\mathbf e_v\notin F$. Hence
\begin{equation}\label{eq:flowpartition}
 \begin{aligned}
 \operatorname{codim}_V F&\le |\mathcal P_F|-1,\\
 \sum_{e:v_e\notin F} k_e&=\sum_{e\text{ crossing }\mathcal P_F}k_e.
 \end{aligned}
\end{equation}
By \eqref{eq:flowcapacity} and \eqref{eq:flowpartition},
\[
 \sum_{e:v_e\notin F}k_e\ge2(p-1)(|\mathcal P_F|-1)\ge2(p-1)\operatorname{codim}_V F.
\]
This proves \eqref{eq:gridfull}, so Theorem~\ref{thm:linearimage} gives $B(X)=V$.

Let $\ell\in\{2,\ldots,p\}$. If every $|A_e|\ge\ell$ and the edge-connectivity is at least $d=\lceil 4(p-1)/(\ell-1)\rceil$, then any partition $\mathcal P$ with $|\mathcal P|\ge2$ satisfies
\[
 2|\{e:e\text{ crosses }\mathcal P\}|=\sum_{S\in\mathcal P}|E(S,N\setminus S)|\ge d|\mathcal P|,
\]
where $E(S,N\setminus S)$ is the set of edges between $S$ and $N\setminus S$. Hence
\[
 \sum_{e\text{ crossing }\mathcal P}(|A_e|-1)
 \ge(\ell-1)d|\mathcal P|/2\ge2(p-1)|\mathcal P|.
\]
This proves \eqref{eq:flowcapacity} for $|\mathcal P|\ge2$. For $|\mathcal P|=1$ both sides of \eqref{eq:flowcapacity} are zero.
\end{proof}

\subsection{Proof of Theorem~\ref{thm:linearimage}}\label{sec:imageproof}
We will find a monomial of large degree whose divisors are linearly independent as functions on $L(X)$. Choose coordinates on $V$ and write $L_i(z)=\sum_e v_{ie}z_e$ for the coordinate forms of $L$. The corresponding forms for the list $E'$ are
\[
 u_i=\sum_{e\in E} v_{ie}\sum_{j=1}^{k_e}x_{e,j}\in A(E')_1\qquad(i\in[n]).
\]
The following lemma relates polynomial identities on $L(X)$ to identities in $A(E')$. We prove it at the end of this subsection.

\begin{lemma}\label{lem:topdegree}
If a polynomial $P\in\F[y_1,\ldots,y_n]$ of degree $d$ vanishes on $L(X)$ and $P_d$ is its part of degree $d$, then $P_d(u_1,\ldots,u_n)=0$ in $A(E')$.
\end{lemma}

\begin{proof}[Proof of Theorem~\ref{thm:linearimage}]
For $\alpha\in\mathbb Z_{\ge0}^n$ write $|\alpha|=\sum_i\alpha_i$ and $u^\alpha=\prod_i u_i^{\alpha_i}$. Among the $\alpha$ with $u^\alpha\ne0$ and $|\alpha|$ maximal, choose the lexicographically least. By \eqref{eq:nilpotence} and Corollary~\ref{cor:maxprod},
\[
 \alpha_i<p\quad(i\in[n]),\qquad |\alpha|\ge\lceil r(E')/2\rceil.
\]
We claim that the monomials
\[
 y^\beta=\prod_i y_i^{\beta_i},\qquad 0\le\beta_i\le\alpha_i\quad(i\in[n]),
\]
are linearly independent as functions on $L(X)$. Suppose a nonzero linear combination $P$ of them vanishes on $L(X)$. Put $d=\deg P$ and choose a term $c_\beta y^\beta$ of degree $d$ with $\beta$ lexicographically largest. By Lemma~\ref{lem:topdegree},
\[
 0=u^{\alpha-\beta}P_d(u_1,\ldots,u_n)=c_\beta u^\alpha.
\]
Indeed, for every other term $c_{\beta'}y^{\beta'}$ of degree $d$, the exponent $\alpha-\beta+\beta'$ has nonnegative entries summing to $|\alpha|$ and is lexicographically smaller than $\alpha$. Hence $u^{\alpha-\beta+\beta'}=0$ by our choice of $\alpha$, proving the second equality. This contradicts $c_\beta u^\alpha\ne0$.

Counting these monomials in the $|L(X)|$-dimensional space of functions $L(X)\to\F$ gives
\[
 |L(X)|\ge\prod_i(\alpha_i+1)\ge p^{|\alpha|/(p-1)}
 \ge p^{\lceil r(E')/2\rceil/(p-1)},
\]
where the second inequality follows from $\log_p(1+t)\ge t/(p-1)$ for $0\le t\le p-1$ by concavity.
\end{proof}

\begin{proof}[Proof of Lemma~\ref{lem:topdegree}]
The polynomial $P(L(z))$ has degree at most $d$ and vanishes on $X$. Its part of degree $d$ is $P_d(L(z))$, since $L$ is linear. By the Combinatorial Nullstellensatz \cite[Theorem~1.2]{alon}, every monomial $\prod_e z_e^{\gamma_e}$ with nonzero coefficient in $P_d(L(z))$ has $\gamma_e\ge |A_e|=k_e+1$ for some $e$. Under the substitution
\[
 z_e=\sum_{j=1}^{k_e}x_{e,j}\qquad(e\in E)
\]
each such monomial vanishes in $A(E')$. Indeed, an empty sum is zero, and every product of $k_e+1$ variables chosen from $x_{e,1},\ldots,x_{e,k_e}$ repeats a variable, whose square is zero. The substitution sends $L_i(z)$ to $u_i$, giving $P_d(u_1,\ldots,u_n)=0$.
\end{proof}

\section{Concluding remarks}
\begin{itemize}
\item \emph{Other fields.}
Theorems~\ref{thm:ann} and~\ref{thm:weights} and Corollaries~\ref{cor:permanent} and~\ref{cor:maxprod} hold over any field $K$ of characteristic $p$, with $K$ in place of $\F$ throughout.

\item \emph{Sharpness.}
Take $V=\F$ and let $E$ consist of $m$ labelled copies of $1$. Then $u(V^*)=\F L$ for $L=\sum_{e\in E}x_e$. We claim that
\begin{equation}\label{eq:firstdegree}
 \min\{d\ge0:\Ann_d(\F L)\ne0\}=\min\{\lceil m/2\rceil,p-1\}.
\end{equation}
The lower bound follows from Theorem~\ref{thm:ann}, since $r(E)=\min\{m,2(p-1)\}$. For $m\ge p-1$ we have
\begin{equation}\label{eq:powerexample}
 L^{p-1}=(p-1)!\sum_{\substack{I\subseteq E\\|I|=p-1}}x_I\ne0,\qquad L^p=0.
\end{equation}
This gives the upper bound when $m\ge2(p-1)$. For $m<2(p-1)$ put $s=\lceil m/2\rceil$. Since
\[
 \dim A(E)_s=\binom ms>\binom m{s+1}=\dim A(E)_{s+1},
\]
multiplication by $L$ has nonzero kernel in degree $s$, proving \eqref{eq:firstdegree}. Taking $m>2(p-1)$ shows that one cannot replace $2(p-1)$ by a larger integer in the definition of $r(E)$ in Theorem~\ref{thm:ann}.

\item \emph{The conjecture of Alon, Linial and Meshulam.}
For a union $E$ of $p$ bases of $V$, recall that $U=u(V^*)$. To prove \cite[Conjecture~4.3]{alm} it would suffice to show that
\[
 \Ann_d(U)\cap\F[u_1,\ldots,u_n]=0\qquad(0\le d<(p-1)n).
\]
Indeed, let $z=\prod_i u_i^{\alpha_i}$ be a nonzero product of maximal degree $d$. Maximality gives $z\in\Ann_d(U)$ as in the proof of Corollary~\ref{cor:maxprod}, and \eqref{eq:nilpotence} gives $d\le(p-1)n$. The proposed bound would force $d=(p-1)n$, giving \eqref{eq:almpermanent} as in the proof of Corollary~\ref{cor:permanent}.

The restriction to $\F[u_1,\ldots,u_n]$ matters even in dimension one. For $p\ge5$ and $p\le m\le 2p-4$, the list of $m$ copies of $1$ contains $p$ disjoint bases, yet \eqref{eq:firstdegree} gives
\[
 \Ann_{\lceil m/2\rceil}(\F L)\ne0,\qquad \lceil m/2\rceil<p-1.
\]
On the other hand, for $0\le d<p-1$ we have $\F[L]\cap A(E)_d=\F L^d$ and $L^{d+1}\ne0$ by \eqref{eq:powerexample}. Thus $\Ann_d(\F L)\cap\F[L]=0$ throughout this range.
\end{itemize}


\begin{thebibliography}{99}
\bibitem{jlpt} F. Jaeger, N. Linial, C. Payan and M. Tarsi, 
Group connectivity of graphs---a nonhomogeneous analogue of nowhere-zero flow properties, \emph{J. Combin. Theory Ser. B} \textbf{56} (1992), 165--182. 
\bibitem{alm} N. Alon, N. Linial and R. Meshulam, 
Additive bases of vector spaces over prime fields, \emph{J. Combin. Theory Ser. A} \textbf{57} (1991), 203--210. 
\bibitem{dh} V. de Quehen and H. Hatami, On the additive bases problem in finite fields, \emph{Electron. J. Combin.} \textbf{23} (2016), P3.33. 
\bibitem{evlt} L. Esperet, R. de Joannis de Verclos, T.-N. Le and S. Thomass\'e, Additive bases and flows in graphs, \emph{SIAM J. Discrete Math.} \textbf{32} (2018), 534--542. \bibitem{npt} J. Nagy, P. P. Pach and I. Tomon, Hyperplane covers of finite spaces and applications, \emph{Trans. Amer. Math. Soc.} \textbf{379} (2026), 137--156.
\bibitem{yu} Y. Yu, The Permanent Rank of a Matrix (Part Three): Note on the Additive Basis Conjecture, arXiv:2510.01300 (2025).
\bibitem{alon} N. Alon, Combinatorial Nullstellensatz, \emph{Combin. Probab. Comput.} \textbf{8} (1999), 7--29.
\bibitem{edmonds} J. Edmonds, Matroid partition, in \emph{Mathematics of the Decision Sciences, Part~1}, 
Amer. Math. Soc., Providence, RI, 1968, 335--345.
\bibitem{hkk} S. Herdade, J. Kim and S. Kopparty, A Cauchy--Davenport theorem for linear maps, \emph{Combinatorica} \textbf{38} (2018), 601--618.
\bibitem{z} Z. Zhou, Additive bases over prime fields via a weighted Koszul complex, hexagon:2612.03157v1.
\end{thebibliography}
\end{document}